\documentclass[11pt,a4paper,reqno]{amsart}
\usepackage[T1]{fontenc}
\usepackage[utf8]{inputenc}
\usepackage{lmodern}
\usepackage{amsmath,amssymb,amsfonts,mathrsfs,amsthm}
\usepackage{mathtools}
\usepackage{enumitem}
\usepackage{booktabs}
\usepackage{tikz}
\usepackage{tikz-cd}
\usetikzlibrary{arrows.meta,positioning,fit}
\usepackage[colorlinks=true,linkcolor=blue,citecolor=blue,urlcolor=blue]{hyperref}
\usepackage[margin=27mm]{geometry}
\usepackage{microtype}
\usepackage{graphicx}
\usepackage[all]{xy}

\numberwithin{equation}{section}

\newtheorem{theorem}{Theorem}[section]
\newtheorem{lemma}[theorem]{Lemma}
\newtheorem{proposition}[theorem]{Proposition}

\theoremstyle{definition}

\theoremstyle{remark}

 \usepackage{todonotes}

\newcommand{\im}{\mathrm{Im}}

\newcommand{\Sym}{\mathrm{Sym}}

\newcommand{\rk}{\mathrm{rk}}
\newcommand{\Gr}{\mathrm{Gr}}

\newcommand{\CHM}{\mathrm{\CHM}}

\newcommand{\Hom}{\mathrm{Hom}}

\usepackage[
urlcolor=blue,
colorlinks=true,
linkcolor=blue,
citecolor=blue,
]{hyperref}

\newcommand{\CC}{\mathbb{C}}

\newcommand{\PP}{\mathbb{P}}

\newcommand{\cO}{\mathcal{O}}

\newcommand{\cU}{\mathcal{U}}

\begin{document}
\title{Algebraic surfaces of general type with $p_g=2q-3$}
\author{Jiabin Du}
\address{Chern Institute of Mathematics and LPMC\\ Nankai University\\Tianjin 300071\\ China}
\email{jiabin.du@nankai.edu.cn}
\author{Songbo Ling}
\address{School of Mathematics\\ Shandong University\\ Jinan 250100\\  China}
\email{lingsongbo@sdu.edu.cn}
\date{\today}
\subjclass[2020]{}

\begin{abstract}
We prove that  every minimal surface $S$ of general type with  $p_g(S)=2q(S)-3$ and $q(S)\geq 6$  admits an irrational pencil of genus at least two and  satisfies $K_S^2=8\chi(\cO_S)$. Together with the work of  Mendes Lopes and  Pardini, we  give  a complete classification of minimal surfaces of general type with  $p_g(S)=2q(S)-3$ and $q(S)\geq 6$.  
\end{abstract}
\maketitle
\vspace*{6pt}
\tableofcontents  

\section{Introduction}

We work over the complex number $\mathbb{C}$ throughout this paper.
	Let $S$ be a minimal irregular surface of general type. We write
\[
q=q(S)=h^0(S,\Omega_S^1),\qquad p_g=p_g(S)=h^0(S,K_S),
\qquad \chi(\cO_S)=1-q+p_g.
\]
An irrational pencil of genus $b$ is a surjective morphism with connected
fibers from $S$ onto a smooth projective curve of genus $b\geq1$.

For a minimal irregular surface $S$ of general type, Beauville \cite{Deb82} proved that  $p_g\geq2q-4$; moreover, equality holds  if and only if $S$ is the product of a curve of genus two and a curve of genus $q-2\geq2$. It is natural to consider the next case, $p_g=2q-3$.
Note that $p_g=2q-3$ implies $q\geq3$.

The case $q=3$ was first studied by Catanese-Ciliberto-Mendes Lopes
\cite{CCL98}, and was completely classified by Hacon-Pardini \cite{HP02} and Pirola
\cite{Pir02} independently. A surface with $p_g=q=3$ is
either the symmetric square of a curve of genus three, with $K_S^2=6$, or a
free diagonal quotient of a product of curves of genera two and three by an
involution, with $K_S^2=8$. The latter surfaces are precisely those admitting
an irrational pencil of genus at least two.

 For minimal surfaces with  $p_g=2q-3$ and $q=4$, Barja-Naranjo-Pirola \cite{BNP07} classified such surfaces admitting an
irrational pencil of genus at least two, whereas examples without such a pencil
were constructed by Schoen \cite{Sch07} (see also \cite{CLR15}).

In the case  $q\geq5$, assuming   the existence of an irrational pencil of genus at least
two,  Mendes Lopes-Pardini \cite[Theorem~1.1]{LP10} classified these surfaces and proved  $K^2=8\chi$.
In general, however,  they proved   $K^2\geq 7\chi-1$ (\cite[Theorem~1.2]{LP10}).
Then they posed two questions: whether these surfaces always satisfy $K^2\geq 8\chi$ \cite[Question~1]{LP10}, and
 whether there exist such surfaces without an irrational
pencil of genus at least two \cite[Question~2]{LP10}.

 Mendes Lopes-Pardini-Pirola \cite{LPP12} studied  the case $q=5$ and gave a negative answer to \cite[Question~2]{LP10}. However, both of the above two questions remain open when $q\geq 6$.
Our first result in this paper answers  both  questions posed by  Mendes Lopes-Pardini \cite[Question~1,~2]{LP10} when  $q\geq 6$.

\nopagebreak[4]
\begin{theorem}\label{thm-main}
Let $S$ be a minimal  surface of general type with
$p_g=2q-3$ and $q\geq 6$. Then $S$ admits an irrational pencil of genus at least
two. In particular, $K_S^2=8\chi(\cO_S)$.
\end{theorem}

Combined  with  the classification theorem of Mendes Lopes-Pardini \cite[Theorem~1.1]{LP10}, we obtain a complete classification
of minimal surfaces of general type with
$p_g=2q-3$ and $q\geq6$.

\begin{theorem}\label{thm-classification}
Let $S$ be a minimal surface of general type with
  $p_g=2q-3$ and  $q\geq6$. Then one of the
following holds:
\begin{enumerate}[label=\textup{(\roman*)},leftmargin=*,itemsep=2pt]
\item $q=6$ and $S\simeq C\times F$, where $C$ and $F$ are smooth
projective curves of genus three.
\item $S\simeq (C\times F)/(\mathbb Z/2)$, where $C$ and $F$ are smooth
projective curves, $g(C)=2q-3$ and $g(F)=2$. The group $\mathbb Z/2$ acts
diagonally on $C\times F$, freely on $C$, and with elliptic quotient on $F$.
The projection onto $C/(\mathbb Z/2)$ induces a genus-two fibration over a
curve of genus $q-1$.
\end{enumerate}
\end{theorem}

\medskip
We outline the proofs of the main theorems below.

Theorem~\ref{thm-classification} follows from Theorem~\ref{thm-main} and   \cite[Theorem~1.1]{LP10} of Mendes Lopes-Pardini. We prove Theorem~\ref{thm-main}   by contradiction. Assume  that $S$  has  no irrational pencil of genus at least two. Based on the result of \cite{LPP11}, the canonical map of $S$ is birational. So we may choose a subspace $V$ of holomorphic one-forms of least dimension $r\geq 6$ whose exterior products span a space of dimension $2r-3$ and the corresponding canonical subsystem  is birational. This birational map factors through the Gauss image surface $\Sigma\subseteq\Gr(2,V^{\vee})$.

The key point is considering the linear section $X$ of Grassmannian $\Gr(2,V^{\vee})$ by $\langle\Sigma\rangle$. The cases $r=6,7$ can be ruled out by the geometry of the Grassmannian and the properties of the Gauss image surface,  whereas for $r\geq 8$, the minimality of the chosen $V$ forces that $X$ contains no line and $\Sigma$ is a smooth connected component of $X$.

It is  standard to compute the Chern identity between Chern classes of $\Sigma$. Via the Gauss differential, the absence of lines on $X$ gives rise to a Chern class relation in terms of $c_2(\Sigma)$. By combining these identities
with the Miyaoka--Yau inequality, we obtain
a contradiction.


\section{A linear section of the Grassmannian}\label{sec-gauss}
Let $S$ be a minimal smooth projective surface of general type with $p_g(S)=2q(S)-3$ and $q(S)\geq 6$. Assume that $S$ has no irrational pencil of genus $\geq 2$.

Let $V\subseteq H^0(S,\Omega_S^1)$ be a  vector subspace of dimension  $r\geq 6$. Let  $w_{V}\colon \bigwedge^2V\to H^0(S,\omega_S)$ be the  wedge product map. It follows that $\ker(w_V)$ contains no nonzero decomposable tensor by Castelnuovo-de Franchis Theorem. Now consider the following commutative diagram
\[
\begin{tikzcd}
\Gr(2,V)\arrow[r,hookrightarrow,"j"]\arrow[d,"\pi_V"']& \PP(\bigwedge^2 V)\arrow[dl,"w_V"]   \\
 \PP(\im(w_V))&
\end{tikzcd}
\]
Since $\pi_{V}^{\ast}\cO_{\PP(\im(w_V))}(1)\cong \cO_{\Gr(2,V)}(1)$ is ample, $\pi_V$ is finite onto its image. It follows that
\begin{equation}\label{rank-inequality}
    \rk(w_V)\geq 2r-3.
\end{equation}

If $V=H^0(S,\Omega_S^1)$, then $p_g(S)=\rk(w_V)=2q(S)-3$ and the canonical linear system $|K_S|$ is birational by \cite{LPP11}. From now on, we choose a vector subspace $V\subseteq H^0(S,\Omega_S^1)$   of least dimension $r\geq 6$ such that $\rk(w_V)=2r-3$ and the linear subsystem $|\im(w_V)|$ defines a  birational map onto its image. The dual of the surjection $\overline{w}_V\colon \bigwedge^2V\to \im(w_V)$  is an injection $\overline{w}_V^{\vee}\colon \im(w_V)^{\vee}\to (\bigwedge^2V)^{\vee}=\bigwedge^2E$. It is a basic linear algebra fact that $\overline{w}_V^{\vee}( \im(w_V)^{\vee})=(\ker(w_V))^{\perp}$, so we can identify $ \im(w_V)^{\vee}$ with $(\ker(w_V))^{\perp}$.

Put $E=V^{\vee}, W=\ker (w_V),  G=\Gr(2,E)$ and $\Lambda=\PP((\ker(w_V)^{\perp})$. Consider the scheme-theoretic intersection
\[
X\coloneqq G\cap \Lambda \subset\PP(\bigwedge^2 E).
\]
Let  $\gamma_V\colon S\dashrightarrow \Gr(2,E)$ be the rational map defined by the evaluation map on $V$, and let $\Sigma$ be the closure of its image with the reduced scheme structure. Let $\phi_V\colon S\dashrightarrow \PP(\im(w_V)^{\vee})$ be the rational map defined by the canonical subsystem $|\im(w_V)|$. It is clear that $\phi_V$ factors through $\gamma_V$ and $\Sigma$ is nondegenerate in $\Lambda=\PP((\ker(w_V)^{\perp})=\PP(\im(w_V)^{\vee})$. By the choice of $V$, $\gamma_V\colon S\dashrightarrow \Sigma$ is birational.

For a vector subspace $C\subset E$ of codimension $\geq 2$, let $p_C\colon E\to E/C$ be the natural quotient map, then its dual $i_C\colon C^{\perp}=(E/C)^{\vee}\to V$ is an inclusion. Consider the composition map
\[
\phi_C\colon \im(w_V)^{\vee}\to \bigwedge^2E\to \bigwedge^2(E/C),
\]
after identifying  $ \im(w_V)^{\vee}$ with $(\ker(w_V))^{\perp}$, $\phi_C=(\wedge^2p_C)|_{W^{\perp}}$. Since $\phi_C$ factors as $\im(w_V)^{\vee}\to \im(w_{C^{\perp}})^{\vee}\to \bigwedge^2(E/C)$, $\ker\phi_C=\ker(w_V)^{\perp}\cap (C\wedge E)$. By inequality~(\ref{rank-inequality}), we infer that 
\begin{equation}\label{estimate}
    \dim (\ker(w_V)^{\perp}\cap (C\wedge E))=\rk(w_V)-\rk(w_{C^{\perp}})\leq 2\dim C.
\end{equation}
 Equality holds precisely when $\rk(w_{C^{\perp}})= 2\dim C^{\perp}-3$.

 Now we give the following easy lemma.
\begin{lemma}\label{lem:tangent-space-X}
 For any closed point $U\in X$, one has
   $\dim T_UX\leq 3$.  
\end{lemma}
\begin{proof}
    For any closed point $U\in X$, $U=\langle u,v\rangle$ is a 2-plane in $E$ with the nonzero Pl\"ucker representative $z=u\wedge v$. Let $\widehat{G}$ and $\widehat{X}$ be the affine cones over $G,X$, respectively. Since $E\otimes_{\CC}\CC[\epsilon]/(\epsilon^2)=E\otimes\epsilon E$, lifting  $u, v$ to the first-order deformation $\mathcal{U}\subset E\otimes_{\CC}\CC[\epsilon]/(\epsilon^2)$ of $U$, say $u+\epsilon a,v+\epsilon b\in E\otimes_{\CC}\CC[\epsilon]/(\epsilon^2)$. Their Pl\"ucker representative is of the form
    \begin{equation*}
       (u+\epsilon a)\wedge(v+\epsilon b)=u\wedge v+\epsilon (a\wedge v+u\wedge b), 
    \end{equation*}
    with $\epsilon^2=0$. As $a,b$ vary in $E$, the first-order terms span $U\wedge E$. Thus $T_{z}(\widehat{G})=U\wedge E$.

    Since $X$ is the scheme-theoretic intersection of $G$ with $\PP((\ker (w_V))^{\perp})$, its affine tangent space at $z$ is \begin{equation*}
        T_{z}\widehat{X}=T_{z}(\widehat{G})\cap (\ker (w_V))^{\perp}=(U\wedge E)\cap (\ker (w_V))^{\perp}.
    \end{equation*}
The differential map of $\widehat{X}-\{0\}\to X$ at $z$ is surjective with kernel $\CC\cdot z=\det U$. Hence  $T_UX\cong \Big((U\wedge E)\cap (\ker (w_V))^{\perp}\Big)/\det U$.  By inequality (\ref{estimate}), we have
    \[
    \dim T_UX+1=\dim (U\wedge E)\cap (\ker (w_V))^{\perp}\leq 4.
    \]
\end{proof}
Following the idea in \cite{mukai1992curves}, we   describe the geometry of $X$ as follows.
\begin{proposition}\label{prop-smooth-gauss}
\leavevmode
 \begin{enumerate}
     \item[\textup{(i)}] If $r\geq 7$, then $X$ contains no Pl\"ucker line;
     \item[\textup{(ii)}] If $r\geq 8$, then $\Sigma$ is a smooth connected component of $X$.
 \end{enumerate}   
\end{proposition}
\begin{proof}
\textup{(i)}. Suppose by contradiction that $X$ contains a Pl\"ucker line $L$. 

\textbf{Step 1. Existence of a line would give the equality in  the rank estimate}

For any two distinct points $P_1,P_2$ of $L$ with the corresponding  Pl\"ucker representatives $z_1,z_2\in\wedge^2 E$. Since $L\subset\Gr(2,E)$, $z_1+z_2$ is also a 2-plane and thus decomposable. It follows that $l=P_1\cap P_2$ is a line and $F=P_1+P_2$ is a 3-dimensional space in $E$. It is easy to see $L=\{U\in\Gr(2,E)|l\subset U\subset F\}=\PP(l\wedge F)\subset X$. Recall that $X=\Gr(2,E)\cap \PP((\ker(w_V)^{\perp})$, so we have $l\wedge F\subset(\ker(w_V)^{\perp}\cap (l\wedge E))$ and $\dim l\wedge F=2$. By inequality~(\ref{estimate}), $\dim (\ker(w_V)^{\perp}\cap (l\wedge E))\leq 2$. We infer that the $(r-1)$-subspace $l^{\perp}\subset V$ satisfies $\rk (w_{l^{\perp}})=2\dim l^{\perp}-3$. 

\textbf{Step 2. Projection modulo the line is birational on $\Sigma$}

We claim that the linear subsystem $|\im (w_{l^{\perp}})|$ induces a birational map. Indeed, by inequality (\ref{rank-inequality}), the restriction to $(\ker(w_V)^{\perp}$ has rank $\rk(w_{F^{\perp}})>0$. Since $\Sigma$ spans $\PP((\ker(w_V)^{\perp})$, the Pl\"ucker vector of a general $U\in\Sigma$ has non-zero image under $\wedge^2p_{F}$, that is, $U\cap F=0$.

Fix such a 2-plane $U=\langle u,v\rangle$ and write $l=\CC\cdot e$. It follows that $p_l(U)=\langle p_l(u),p_l(v)\rangle$ is a plane in $E/l$. Suppose that $U'\in\Sigma$ satisfies $p_{l}(U')=p_{l}(U)$. Since both $U'$ and $p_l(U')=\langle p_l(u),p_l(v)\rangle$ are planes, the restriction $p_l\colon U'\to p_l(U')$ is an isomorphism. That is, there exist unique basis vectors $u',v'\in U'$ such that $p_l(u')=p_l(u)$ and $p_l(v')=p_l(v)$. So $u'-u,v'-v\in \ker p_{l}=\CC\cdot e$ and we can write $u'=u+ae$ and $v'=v+be$ for some constants $a,b\in\CC$. We infer that $U'=\langle u+ae,v+be\rangle$. Since $U,U'\in\Sigma\subset X\subset \Lambda$, the Pl\"ucker vectors $u\wedge v,(u+ae)\wedge (v+be)\in W^{\perp}$. Thus one has
\begin{equation*}
    (u+ae)\wedge (v+be)-u\wedge v=e\wedge(av-bu)\in W^{\perp}\cap (l\wedge E)=l\wedge F
\end{equation*}
and $av-bu\in F\cap U=0$. So, $a=b=0$ and $U=U'$. This proves that $\rho_l|_{\Sigma}$ is generically injective and hence birational onto its image. 

\textbf{Step 3. Contradiction to the minimality}

Composing with the birational map $\gamma_{V}\colon S\dashrightarrow \Sigma$, we know that $|\im(w_{l^{\perp}})|$ defines a birational map onto its image. This contradicts the minimality of the chosen $V$.

\medskip

\textup{(ii)}. \textbf{Step 1. Project modulo a plane}

Fix a closed point $U\in X$. 
Any two distinct planes in $X$ are disjoint. Indeed, if two planes $U, U'$  meet in a line $l$, say $l=\CC\cdot e, U=\langle u, e\rangle, U'=\langle u',e\rangle$. Their Pl\"ucker points  $[e\wedge u]$ and $[e\wedge u']$ would generate a line $[a(e\wedge u)+b(e\wedge u')]=[e\wedge (au+bu')]$ with $[a:b]\in\PP^1$. This line would lie in $X$, which contradicts \textup{(i)}. This implies that the projection $p_U\colon E\to E/U$ defines $\rho_U\colon \Sigma-\{U\}\to \Gr(2,E/U) $ by $\rho_U(P)=p_U(P)$  for any $P\in \Sigma-\{U\}$.

\textbf{Step 2. The birationality of the project}

By Lemma~\ref{lem:tangent-space-X}, the space $W_U\coloneqq \Big((U\wedge E)\cap (\ker (w_V))^{\perp}\Big)/\det U$ has dimension $\leq 3$. 
Fix $0\neq \tau\in \det U$, wedging with $\tau$ identifies $\wedge^2(E/U)$ with the subspace $\tau\wedge \bigwedge^2 E\subset \bigwedge^4 E$. Now 
 one has a well-defined quadratic map
\begin{equation*}
    q_U\colon W_U\to \bigwedge^2(E/U), y\mapsto\frac{1}{2}y\wedge y.
\end{equation*}
Let $B\coloneqq \textnormal{Span}\{q_U(y)|y\in W_U\}\subseteq \bigwedge^2(E/U)$. Since a quadratic map in three variables has only six coefficient vectors, $\dim B\leq 6$ and $\dim \PP(B)\leq 5$.

Suppose that two distinct points $P,P'\in \Sigma$ project to the same plane $D\subset E/U$. Choose a basis of $D$ and lift it to a basis of each of $P$ and $P'$, denote by $z,z'$ their Pl\"ucker vectors in $(\ker (w_V))^{\perp}$. Since $z,z'$ have the same image in $\bigwedge^2(E/U)$, we have $y=z-z'\in W_U$.
 Note that $P\cap P'=\{0\}$,  $P\oplus P'=p_{U}^{-1}(D)$ is a 4-dimensional subspace of $E$. So $y\wedge y=-2z\wedge z'$ spans $\wedge^4p_U^{-1}(D)$. It follows that for every such $D$, its Pl\"ucker point belongs to a fixed projective subspace $\PP(B)$.
 
 On the other hand, $\rk(w_{U^{\perp}})-1\geq 2(r-2)-4\geq 8$. For a general point $D\in \rho_U(\Sigma-\{U\})$, its Pl\"ucker point $[\wedge^2D]$  lies outside $\PP(B)$ and  there is a unique $P\in \Sigma-\{U\}$ such that $\rho_U(P)=D$. That is, $\rho_{U}|_{\Sigma}$ is birational onto its image. Composing this map with the birational map $\gamma_V$, we infer that $|\im(w_{U^{\perp}}) |$ induces a birational map.

\textbf{Step 3. Apply Minimality and conclude smoothness}

If $\dim T_UX=3$, then $\dim (U\wedge E)\cap (\ker (w_V))^{\perp}\Big)=1+\dim T_UX=4=2\dim U$. The equality  in (\ref{estimate}) yields $\rk (U^{\perp})=2\dim U^{\perp}-3$. Since $\dim U^{\perp}=r-2\geq 6$, this also contradicts the minimality of the chosen $V$.

Now for each closed point $U\in \Sigma$, we have
\begin{equation*}
    2=\dim\cO_{\Sigma,U}\leq \dim\cO_{X,U}\leq \dim T_{U}X\leq 2,
\end{equation*}
and thus $\cO_{X,U}$ is a regular local ring of dimension two. Since $\Sigma$ is an irreducible closed surface, it is an irreducible component of $X$. Moreover, each point of $\Sigma$ lies in a unique irreducible component of $X$, since its local ring is regular and hence an integral domain. Thus $\Sigma$ is disjoint from any other components, that is, it is a smooth connected component of $X$.
\end{proof}

\section{The conormal bundle of a linear section}\label{sec-conormal}
In this section we
  derive the  Chern class identities for smooth components of $X$, which will be  used in Sections~\ref{sec-ranks} and~\ref{sec-tangent}.
We use the   notation of Section~\ref{sec-gauss}. Let $Z$ be an irreducible
component of $X$ along which $X$ is smooth, and write $t=\dim Z$. Let $U,Q$ be the tautological subbundle and quotient bundle of $E\otimes\cO_G$ on $G$.  Restricting the tautological exact sequence on $G$ to $Z$, we get
\[
0\longrightarrow U\longrightarrow E\otimes\cO_Z
\longrightarrow Q\longrightarrow0,
\qquad \rk U=2,\quad\rk Q=n=r-2.
\]
Here we use the
same letters $U,Q$ for the restrictions  of $U,Q$ to $Z$ by abuse of notation.
We set
\[
H:=c_1(U^\vee),\qquad  
R:=N^\vee_{Z/\Lambda}(H),
\]
where $H$ also denotes the restriction of the Pl\"ucker class to $Z$. For simplicity,  we set
\[
a:=\frac{2(2n-3)}{n},\qquad
b:=\frac{4(n-2)(2n-3)}{n(n+1)}.
\]

The main result of this section is as follows
\begin{proposition}\label{prop-conormal}
Let $X=\Gr(2,E)\cap\Lambda$ be the linear section constructed in
Section~\ref{sec-gauss}, and let $Z$ be an irreducible component of $X$ such
that $X$ is smooth along $Z$. With the notation above, the following
hold.
\begin{enumerate}[label=\textup{(\roman*)},leftmargin=*,itemsep=2pt]
\item If $\dim Z=3$, then $nK_Z\equiv -6H$, where $\equiv$ denotes numerical
equivalence.
\item If $\dim Z=2$, then
\begin{equation}\label{eq-surface-conormal}
0=K_Z^2-c_2(T_Z)+(4-a)K_Z\cdot H+(6-2a)H^2+bc_2(U^\vee).
\end{equation}
\end{enumerate}
\end{proposition}

\begin{proof}
\textit{\bf Step 1. Construction of   a nowhere vanishing section.}
The absence of decomposable elements in the kernel suggests passing to the Grassmann bundle parametrizing rank-two quotients of \(Q\), where decomposable two-forms are encoded by the determinant of the universal quotient.  We first construct a surjective morphism of vector bundles
\begin{equation}\label{eq-conormal-quotient}
\bigwedge^2 Q^\vee\twoheadrightarrow R.
\end{equation}
At a point of $Z$ represented by a two-plane $P\subset E$, the tangent space
to $G$ is $\Hom(P,E/P)$. Under the Pl\"ucker embedding, the affine tangent
space of the cone over $G$ is $P\wedge E$, whose annihilator in
$\bigwedge^2 E^\vee$ is $\bigwedge^2(E/P)^\vee$. Thus the twisted conormal
bundle of $G$ in its Pl\"ucker space is $\bigwedge^2 Q^\vee$.

Since $X=G\cap\Lambda$ and $X$ is smooth along $Z$,
we have $T_zZ=T_zG\cap T_z\Lambda$ in the ambient tangent space for every
$z\in Z$. Restricting linear forms to $W^\perp$, we get
the surjection \eqref{eq-conormal-quotient}, whose kernel at $P$ is
\[
W\cap\bigwedge^2(E/P)^\vee.
\]
 By the Castelnuovo–de Franchis Theorem, the kernel contains no nonzero decomposable two-form, since such a form would give rise to an irrational pencil of genus at least two.

Let $p:Y=\Gr_Z(2,Q)\to Z$ be the Grassmann bundle of rank-two quotients,
with universal quotient $D$, and put $y=c_1(\det D)$ and $d=2n-4$.
By taking the dual and second exterior power of the universal quotient
$p^*Q\twoheadrightarrow D$, we obtain a line subbundle
$\det D^\vee\hookrightarrow p^*(\bigwedge^2 Q^\vee)$.
Composing with the pullback of \eqref{eq-conormal-quotient}, we get
\[
\det D^\vee\longrightarrow p^*(\bigwedge^2 Q^\vee)
\longrightarrow p^*R.
\]
 Since every nonzero element of $(\det D^\vee)$ is decomposable and the kernel of $(\bigwedge^2 Q^\vee\to R)$ contains no nonzero decomposable element, this morphism is nowhere zero. Equivalently, $(p^*R\otimes\det D)$ admits a nowhere vanishing section.

\medskip
\noindent\textit{\bf Step 2. Vanishing  of a top Chern class.}
 This nowhere vanishing section of $p^*R\otimes\det D$
embeds $\cO_Y$ as a line subbundle with locally free quotient of rank $k-1$,
where $k=\rk R=2n-t$. By the Whitney sum formula 
\cite[Theorem~3.2(e)]{Ful98} and the splitting principle, we have
\begin{equation}\label{eq-topchernzero}
c_k(p^*R\otimes\det D)=\sum_{j=0}^k p^*c_j(R)y^{k-j}=0.
\end{equation}
Applying $p_*$ to \eqref{eq-topchernzero} and using the projection formula,
we get
\begin{equation}\label{eq-chern-push}
0=\sum_{j=0}^k c_j(R)\,p_*y^{k-j}.
\end{equation}

 Put $d=2n-4$. The relative dimension of $p:\,Y\rightarrow Z$ is $d$ and 
 $k=d+4-t$ ~$(t=2,3)$, only the push-forwards of $y^d,y^{d+1}, y^{d+2}$ are relevant. Set
\[
\delta:=\deg\operatorname{Gr}(2,n)
=\frac{(2n-4)!}{(n-2)!(n-1)!}.
\]
The Grassmann-bundle formula  
\cite[Theorem~0.1]{KT15}, specialized to relative rank two, gives
\[
p_*y^d=\delta,\quad
p_*y^{d+1}=\delta a\,c_1(Q),\quad
p_*y^{d+2}
=\delta\bigl((a+b)c_1(Q)^2-bc_2(Q)\bigr).
\]

Recall that $c(U)=1-H+c_2(U^\vee)$,  by the tautological exact sequence, we have $c(U)c(Q)=1$ and thus  $c_1(Q)=H$, $c_2(Q)=H^2-c_2(U^\vee)$. Hence the above identities become
\begin{equation}\label{eq-threepush}
 p_*y^d =\delta, \quad p_*y^{d+1}=\delta aH,\quad p_*y^{d+2}=\delta (aH^2+bc_2(U^\vee)).
\end{equation}
 Applying \eqref{eq-chern-push} and
\eqref{eq-threepush} in the cases $t=3$  and $t=2$, we get 
\begin{equation}
\begin{cases}
c_1(R)=-aH, & t=3,\\[4pt]
c_2(R)+aHc_1(R)+aH^2+bc_2(U^\vee)=0, & t=2.
\end{cases}
\label{eq-Rchernrelation}
\end{equation}

\medskip
\noindent\textit{\bf Step 3. Intrinsic Chern classes.}
It remains to express $c_1(R)$ and $c_2(R)$ in terms of the intrinsic Chern
classes of $Z$ and the Pl\"ucker class. By the twisted conormal sequence and
the Euler sequence on $\Lambda=\mathbb P^{2n}$, we have
\[
0\longrightarrow R\longrightarrow\Omega_\Lambda^1(H)|_Z
\longrightarrow\Omega_Z^1(H)\longrightarrow0
\]
and
\[
0\longrightarrow\Omega_\Lambda^1(H)|_Z\longrightarrow
\cO_Z^{\oplus(2n+1)}\longrightarrow\cO_Z(H)\longrightarrow0.
\]
In particular, in the Grothendieck group $K^0(Z)$,
\[
[R]=(2n+1)[\cO_Z]-[\cO_Z(H)]-[\Omega_Z^1(H)].
\]
By the Whitney sum formula \cite[Theorem~3.2(e)]{Ful98}, we get
\[
c(R)=\frac{1}{(1+H)c(\Omega_Z^1(H))}.
\]
Since $\rk\Omega_Z^1=t$ and $c_1(\Omega_Z^1)=K_Z$, by comparing the terms
of degree one we obtain
\begin{equation}\label{eq-c1R}
c_1(R)=-K_Z-(t+1)H.
\end{equation}

(i) For $t=3$, by $c_1(R)=-aH$ and \eqref{eq-c1R} we get
$K_Z=(a-4)H=-\frac6n H$ in $A^1(Z)_{\mathbb Q}$.

(ii) For $t=2$, by the splitting principle applied to $\Omega_Z^1(H)$ we have
\[
\begin{aligned}
c_1(\Omega_Z^1(H))=K_Z+2H, \quad
c_2(\Omega_Z^1(H))=c_2(T_Z)+K_ZH+H^2.
\end{aligned}
\]
By expanding $c(R)=((1+H)c(\Omega_Z^1(H)))^{-1}$ to degree two, we get
\[
\begin{aligned}
c_2(R)=K_Z^2+4K_ZH+6H^2-c_2(T_Z).
\end{aligned}
\]
Substituting this and $c_1(R)=-K_Z-3H$ into \eqref{eq-Rchernrelation} and
taking degrees, we get
\[
0=K_Z^2-c_2(T_Z)+(4-a)K_Z\cdot H+(6-2a)H^2+bc_2(U^\vee).
\]
\end{proof}

\section{Excluding the two exceptional ranks}\label{sec-ranks}

We now remove the restriction $r\geq8$ in Proposition~\ref{prop-smooth-gauss}
by ruling out the two exceptional ranks $r=6,7$. The threefold conormal
identity first shows that $X$ has dimension two in these cases. We then use
adjunction for a complete-intersection surface containing $\Sigma$ and the
fact that the biratioanl map from $S$ to $\Sigma$ is defined by a canonical subsystem.

\begin{proposition}\label{prop-rge8}
Let $S$ be a minimal surface  of general type with $p_g=2q-3$ and $q\geq 6$.  Assume that $S$
has no irrational pencil of genus at least two.  Then for the linear subspace 
$V\subset H^0(S,\Omega_S^1)$   chosen  in Section~\ref{sec-gauss},   we have 
$r=\dim V\geq 8$.
\end{proposition}
\begin{proof}
    Since $\Sigma\subseteq X$, by Lemma \ref{lem:tangent-space-X}, we have $2\leq \dim X\leq 3$. If $Z$ is a threefold component of $X$, then for each closed point of $x\in Z$, $3=\dim\cO_{Z,x}\leq \dim\cO_{X,x}\leq \dim T_{x}X\leq 3$. Thus $X$ is smooth along $Z$. By Proposition \ref{prop-conormal}, $(r-2)K_Z\equiv -6H$. Since $Z$ is an irreducible component of $G\cap\Lambda$, by the B\'ezout inequality \cite[Example~8.4.6]{Ful98}, we have   $\deg Z\leq \deg G\cdot\deg\Lambda=\deg G$.
    
\medskip
    \noindent \textit{\bf Case $r=6$.} By \cite[Corollary~1.11]{mukai1992curves}, $G=\Gr(2,6)\subset\PP^{14}$ has degree $14$. On the smooth threefold $Z$, the Cartier divisor $D\coloneqq -K_Z-H$ satisfies $H\equiv 2D$ and $K_Z\equiv -3D$. In particular, $D$ is ample. For any sufficiently large odd integer $m$, two general members in $|mD|$ meet in a smooth curve $C$. By adjunction formula, $2g(C)-2=(K_Z+2mD)\cdot (mD)^2=(2m-3)m^2D^3$. It follows that $D^3$ is even, since $m$ is odd. Hence  $\deg Z=8D^3\geq 16$, which contradicts the fact $\deg Z\leq 14$.

Thus $X=G\cap\PP^8$ is a complete intersection surface of six hyperplane divisors on $G$, and $K_G=-6H$. It follows that $\omega_X\cong \cO_X$ by adjunction formula. By Serre duality and Kodaira vanishing, $H^i(G,\cO_G(-mH))=0$ for $m\geq 1,0\leq i<\dim G$. Consider the successive hyperplane cutting $G=T_0\supset T_1\supset\cdots\supset T_{6}=X$, we have $H^i(T_j,\cO_{T_{j}}(-mH))=0$ for $m\geq 1,0\leq i<\dim T_{j}$ by induction. From the standard short exact sequence $0\to \cO_{G}(-H)\to\cO_{G}\to\cO_{T_1}\to 0$, we infer that $H^0(G,\cO_G)\cong H^0(T_1,\cO_{T_{1}})$ and thus $H^0(X,\cO_X)\cong H^0(G,\cO_{G})\cong \CC$. Therefore, $p_g(X)=1$.

Now eliminating the indeterminacy of $\gamma_V\colon S\dashrightarrow\Sigma$, we obtain a birational morphism $\gamma\colon\widetilde{S}\to\Sigma$. It follows that $\gamma_{\ast}\omega_{\widetilde{S}}\to\omega_{\Sigma}$ is injective and hence $H^0(\widetilde{S},\omega_{\widetilde{S}})\hookrightarrow H^0(\Sigma,\omega_{\Sigma})$. On the other hand, for the closed immersion $i\colon \Sigma\to X$, by \cite[Proposition~5.68]{KM98}, we have 
\begin{equation*}
    i_{\ast}\omega_{\Sigma}\cong \mathcal{H}om(i_{\ast}\cO_{\Sigma},\omega_X)\hookrightarrow\omega_{X},
\end{equation*}
 and then $H^0(\Sigma,\omega_{\Sigma})\hookrightarrow H^0(X,\omega_{X})$. Combining above two injections, we infer that $p_g(S)\leq h^0(X,\omega_X)=1$, which is absurd.

\medskip
\noindent \textit{\bf Case $r=7$.} By \cite[Corollary~1.11]{mukai1992curves}, $G=\Gr(2,7)\subset\PP^{20}$ has degree $42$. If $Z$ were a  threefold component, then the Cartier divisor $D\coloneqq -K_Z-H$ would satisfy $H\equiv 5D$ since $5K_Z\equiv -6H$. Since  $D$ is ample, it follows that  $\deg Z=125D^3\geq 125>42$. Thus $\dim X=2$.

Choose eight hyperplanes from $W=\ker(w_V)$, cutting $\Gr(2,7)$ by these eight hyperplanes yields a surface $Y$ with $\Sigma\subseteq X\subseteq Y$. By adjunction formula, $\omega_Y\cong \cO_Y(H)$ since $K_G=-7H$. The same argument as in  the case $r=6$ yields $H^0(Y,\cO_Y)=\CC$.

Again eliminating the indeterminacy of $\gamma_V\colon S\dashrightarrow\Sigma$, we obtain a birational morphism $\gamma\colon\widetilde{S}\to\Sigma$, which is defined by $\gamma^{\ast}H$. We can write $K_{\widetilde{S}}\sim_{\textnormal{lin}}\gamma^{\ast}H+Z$, where $Z$ is an effective divisor. A nonzero section in $H^0(\widetilde{S},\cO_{\widetilde{S}}(Z))$ yields a nonzero map $\gamma^{\ast}\cO_{\Sigma}(H)\to\omega_{\widetilde{S}}$ and thus a nonzero map $\cO_{\Sigma}(H)\to \gamma_{\ast}\omega_{\widetilde{S}}$ by adjunction. Write $i\colon \Sigma\to Y$ the inclusion map. Observe that the trace map $\gamma_{\ast}\omega_{\widetilde{S}}\to\omega_{\Sigma}$ is injective and $i_{\ast}\omega_{\Sigma}\cong \mathcal{H}om(i_{\ast}\cO_{\Sigma},\omega_Y)\hookrightarrow\omega_{Y}$. It follows that the composition $i_{\ast}\cO_{\Sigma}(H)\to i_{\ast}\gamma_{\ast}\omega_{\widetilde{S}}\hookrightarrow i_{\ast}\omega_{\Sigma}\hookrightarrow\omega_{Y}\cong\cO_Y(H)$ is a nonzero map. Twisting by $\cO_Y(-H)$ and composing with the quotient map $\cO_{Y}\to i_{\ast}\cO_{\Sigma}$ gives rise to a nonzero map $i_{\ast}\cO_{\Sigma}\to\cO_{Y}\to i_{\ast}\cO_{\Sigma}$, which is multiplication by a nonzero scalar. So $\cO_{Y}\cong i_{\ast}\cO_{\Sigma}$ and $Y=\Sigma$.

For each of the eight cuts, let $D=T\cap V(l)$, where $T$ is an intermediate section and $l$ a general linear form on $\PP^{20}$. From the short exact sequence
\begin{displaymath}
   \begin{tikzcd}
    0\arrow[r]&\cO_{T}\arrow[r,"l"]&\cO_{T}(H)\arrow[r,"res"]&\cO_{T}(H)\arrow[r]&0
\end{tikzcd} 
\end{displaymath}
and $H^0(T,\cO_{T})=\CC$, we infer that every section of $\cO_{T}(H)$ vanishing on $D$ is a scalar of $l|_{T}$. Since $G$ spans $\PP^{20}$,we have $<Y>=\PP^{12}$. On the other hand, $<\Sigma>=\PP(\ker(w_{V})^{\perp})=\PP^{10}$. This contradicts the above conclusion that $Y=\Sigma$.
    
\end{proof}

\section{Existence of an irrational pencil}
\label{sec-tangent}

In this section, we first  establish a second Chern class identity  from the differential
of the Gauss map. The absence of lines in $X$ allows us to identify the
tangent bundle of $\Sigma$ with a line-bundle twist of the dual tautological
subbundle. Combining this identity with Proposition~\ref{prop-conormal} and
the  Miyaoka--Yau inequality, we complete the proof of the main
theorems.

By Propositions~\ref{prop-smooth-gauss} and~\ref{prop-rge8}, $\Sigma$ is a
smooth projective surface birational to $S$, and $X$ is smooth along $\Sigma$.
For simplicity, in this section, we use the following notation 
\[
 H=c_1(U^\vee),\quad 
e(\Sigma)= c_2(T_\Sigma),\quad \chi=\chi(\cO_\Sigma).
\]

\subsection{The tangent bundle of the Gauss surface}

\begin{proposition}\label{prop-tangent}
Let $S$ be a minimal surface of general type with $p_g=2q-3$, $q\geq 6$. Assume  that $S$ has no irrational pencil of genus at least two. Let $\Sigma$ be the smooth
Gauss image constructed above. Then there exists
a line bundle $N$ on $\Sigma$ such that $T_\Sigma\simeq U^\vee\otimes N$. 

In particular, we have 
\begin{equation}\label{eq-tangent-identity}
4c_2(U^\vee)-H^2=4e(\Sigma)-K^2_{\Sigma}.
\end{equation}
\end{proposition}

\begin{proof}
We use notations as in Sections \ref{sec-gauss} and \ref{sec-conormal}.

\textit{\bf Step 1. The   differential of the  Gauss map.}
 Since $S$ and $\Sigma$ are  smooth   birational projective
surfaces, we identify their spaces of global holomorphic one-forms. Consider the dual evaluation morphism
\[
\operatorname{ev}^{\vee}:T_\Sigma\longrightarrow
E\otimes\cO_\Sigma=V^\vee\otimes\cO_\Sigma.
\]
By the construction of the Gauss map, its image coincides with the tautological subbundle $U$ on a dense open subset of \(\Sigma\). Hence it factors through a morphism
\[
\alpha:T_\Sigma\longrightarrow U,
\]
which is generically an isomorphism.

The differential of the inclusion $i:\Sigma\hookrightarrow G$ gives a
morphism
\[
di:T_\Sigma\longrightarrow T_G|_\Sigma\simeq U^\vee\otimes Q.
\]
 Contracting the
first factor, we obtain
\[
\beta:T_\Sigma\otimes U\longrightarrow Q,\qquad
\beta_x(t\otimes u)=di_x(t)(u).
\]

\medskip
\noindent\textit{\bf Step 2. Symmetry and the kernal of $\beta$.}
On the open subset where $\alpha$ is an isomorphism, put
\[
  \gamma=\beta\circ(\operatorname{id}_{T_\Sigma}\otimes\alpha):
  T_\Sigma\otimes T_\Sigma\longrightarrow Q.
\]
We claim that $\gamma$ is symmetric. Indeed, fix $x\in\Sigma$ in this open subset
and $v\in V=E^\vee$ annihilating $U_x$. Let $\omega_v$ be the corresponding
holomorphic one-form on $\Sigma$. By construction,
\[
  \omega_v(Y)=\langle v,\alpha(Y)\rangle,
  \qquad \omega_v(x)=0.
\]
Consequently, for local vector fields $X,Y$,
\begin{align*}
  \langle v,\gamma(X,Y)-\gamma(Y,X)\rangle_x
  &=X(\omega_v(Y))-Y(\omega_v(X))\\
  &=d\omega_v(X,Y)+\omega_v([X,Y])\\
  &=0,
\end{align*}
since $\Sigma$ is compact K\"ahler and hence $d\omega_v=0$. As the annihilator
of $U_x$ is $Q_x^\vee$, this proves the claim.

It follows that
\[
  \rk\beta_x\leq\rk\Sym^2T_{\Sigma,x}=3
\]
on a dense open subset. Hence $\bigwedge^4\beta=0$ identically, and therefore
$\rk\beta_x\leq 3$ everywhere.

We next show that $\ker\beta_x$ contains no nonzero decomposable tensor. Otherwise,
let $t\otimes u\in\ker\beta_x$ be nonzero. Then $di_x(t)(u)=0$. Since $di_x$ is
injective, $di_x(t)$ has rank one. Choose a basis $u_1,u_2$ of $\cU_x$ and
$w\in E$ such that
\[
  di_x(t)(u_1)=0,\qquad di_x(t)(u_2)=\bar w\neq0.
\]
The Pl\"ucker line
\[
  L=\mathbb P\langle u_1\wedge u_2,\,u_1\wedge w\rangle
\]
lies in $G$, and its tangent direction at $x$ is precisely $di_x(t)$. Since this
direction belongs to $T_x\Lambda$ and $\Lambda$ is linear, we have $L\subset\Lambda$.
Thus $L\subset X$, contradicting Proposition 2.2.
 Therefore $\ker\beta_x$ contains no
nonzero decomposable tensor.

Now identify $T_{\Sigma,x}\otimes U_x$ with the space of $2\times2$ matrices.
The decomposable tensors form the determinant quadric in $\mathbb P^3$. If
$\dim\ker\beta_x\geq2$, its projectivization contains a line, which must intersect
this quadric. This is impossible. Hence
\[
  \dim\ker\beta_x=1
\]
for every $x\in\Sigma$.

It follows that $N:=\ker\beta$ is a line bundle. 
The inclusion 
$$N\hookrightarrow T_\Sigma\otimes U\simeq\operatorname{Hom}(U^\vee,T_\Sigma)$$
induces a natural contraction morphism
\[
N\otimes U^\vee\longrightarrow T_\Sigma.
\]
Since every nonzero element of $N_x$ is non-decomposable, this morphism is an
isomorphism on every fibre. Consequently,
\[
  T_\Sigma\simeq U^\vee\otimes N.
\]

\medskip
\noindent\textit{\bf Step 3. The Chern class identity.}
 For any rank-two vector bundle $F$, its discriminant
\[
  \Delta(F)=4c_2(F)-c_1(F)^2
\]
is invariant under tensoring by a line bundle. Therefore
\[
  \Delta(T_\Sigma)=\Delta(U^\vee\otimes N)=\Delta(U^\vee).
\]
Taking degrees and using $c_1(T_\Sigma)=-K_\Sigma$, we obtain
\[
  4e(\Sigma)-K_\Sigma^2=4c_2(U^\vee)-H^2.
\]
This proves \eqref{eq-tangent-identity} and completes the proof.
\end{proof}

\subsection{Proof of the main theorems}

We now combine the two Chern class identities to complete the proofs of   the main theorems.

\begin{proof}[Proof of Theorem~\ref{thm-main}]
Let $S$ be a minimal surface of general type with $p_g=2q-3$ and $q\geq 6$.
Suppose by contradiction that $S$ has no irrational pencils of genus $\geq 2$.  Combining  the
Miyaoka--Yau inequality (see \cite{Miy77}\cite{Yau77})  with Noether's formula, we obtain 
\begin{equation}\label{eq-strong-e}
e(\Sigma)-3\chi(\cO_{\Sigma})\geq 0.
\end{equation}

Applying  Proposition~\ref{prop-conormal}\textup{(ii)}   to $Z=\Sigma$, we  get 
\[
0=K_{\Sigma}^2-e(\Sigma)+(4-a)K_{\Sigma}\cdot H+(6-2a)H^2+bc_2(U^\vee).
\]
By Proposition~\ref{prop-tangent}, Noether's formula and the definitions of $a$ and $b$, we get
\begin{equation}\label{eq-final-identity}
0=\left(6+\frac{3b}{4}\right)\chi(\cO_{\Sigma})
+\left(\frac{5b}{4}-2\right)(e(\Sigma)-3\chi(\cO_{\Sigma}))
+\frac6n K_{\Sigma}\cdot H+\frac{3(n+6)}{n(n+1)}H^2.
\end{equation}
Since $n=r-2\geq6$, we have
\[
b-2=\frac{6(n-1)(n-4)}{n(n+1)}>0.
\]
In particular, $6+3b/4>0$ and $5b/4-2>0$. By
\eqref{eq-strong-e}, $e(\Sigma)-3\chi(\cO_{\Sigma})\geq0$. Moreover, $K_{\Sigma}$ is big because
$\Sigma$ is of general type, and $H$ is ample; hence $K_{\Sigma}\cdot H>0$ and
$H^2>0$. It follows that the right-hand side of
\eqref{eq-final-identity} is strictly positive, a contradiction.

Therefore $S$ admits an irrational pencil of genus at least two. By
\cite[Theorem~1.1]{LP10}, we get $K_S^2=8\chi(\cO_S)$.
\end{proof}

\begin{proof}[Proof of Theorem~\ref{thm-classification}]
By Theorem~\ref{thm-main}, $S$ admits an irrational pencil of genus at least
two. Then the  classification follows from \cite[Theorem~1.1]{LP10}. 

\end{proof}


\section*{Acknowledgments}

Part of this work was carried out during the first named author's postdoctoral stay at the Shanghai Center for Mathematical Sciences, and he owes many thanks to Professor Zhi Jiang for helpful suggestions and discussions on this topic.  This work  is supported by NSFC (No. 12601081 and 12501056) and Nankai Zhide Foundation.

\bibliographystyle{alpha}
\bibliography{ref}
\end{document}